\documentclass[12pt]{amsart}
\usepackage[margin=1in]{geometry}
\usepackage{amsmath,amsfonts,amsthm,amssymb,bbm}
\usepackage{graphicx,color,dsfont}
\usepackage{enumitem}
\usepackage{fourier}

\newtheorem{theorem}{Theorem}
 
\newtheorem{lemma}{Lemma}
\newtheorem{proposition}{Proposition}
\newtheorem{remark}{Remark}

\newtheorem{definition}{Definition}
\newtheorem{corollary}{Corollary}

\newtheorem{claim}{Claim}

\newcommand{\f}[2]{\frac{#1}{#2}}
\newcommand{\dpr}[2]{\langle #1,#2 \rangle}

\newcommand{\ga}{\gamma}

\newcommand{\de}{\delta}

\newcommand{\De}{\Delta}

\newcommand{\ka}{\kappa}
\newcommand{\la}{\lambda}

\newcommand{\si}{\sigma}

\newcommand{\om}{\omega}

\newcommand{\R}{\rone}

\newcommand{\rone}{\mathbb R}

\newcommand{\eps}{\epsilon}

\newcommand{\cl}{\mathcal L}

\newcommand{\ch}{\mathcal H}

\newcommand{\p}{\partial}

\newcommand{\beq}{\begin{equation}}
\newcommand{\eeq}{\end{equation}}
\newcommand{\beqna}{\begin{eqnarray*}}
\newcommand{\eeqna}{\end{eqnarray*}}
\newcommand{\beqn}{\begin{equation*}}
\newcommand{\eeqn}{\end{equation*}}
\newcommand{\bp}{\begin{proof}}
\newcommand{\ep}{\end{proof}}
\newcommand{\bprop}{\begin{proposition}}
\newcommand{\eprop}{\end{proposition}}
\newcommand{\bt}{\begin{theorem}}
\newcommand{\et}{\end{theorem}}
\newcommand{\bex}{\begin{Example}}
\newcommand{\eex}{\end{Example}}
\newcommand{\bc}{\begin{corollary}}
\newcommand{\ec}{\end{corollary}}
\newcommand{\bcl}{\begin{claim}}
\newcommand{\ecl}{\end{claim}}
\newcommand{\bl}{\begin{lemma}}
\newcommand{\el}{\end{lemma}}

\begin{document}

\title
[Global stability of the  traveling kinks of the BBM-Burgers equation]
{Global stability of the  traveling kinks of the BBM-Burgers equation}

\author[Celine Li]{\sc  Celine Li}
\address{ Department of Mathematics,
	University of Alabama - Birmingham, 
	University Hall, Room 4005, 
	1402 10th Avenue South
	Birmingham AL 35294-1241
}
\email{xli6@uab.edu}

\author[Milena Stanislavova]{\sc  Milena Stanislavova}
\address{ Department of Mathematics,
	University of Alabama - Birmingham, 
	University Hall, Room 4005, 
	1402 10th Avenue South
	Birmingham AL 35294-1241
}
\email{mstanisl@uab.edu}

\date{\today}



\thanks{Stanislavova is partially supported by the NSF, under award \# 2210867}

\begin{abstract}
We study the following Benjamin-Bona-Mahony-Burgers (BBM-Burgers) equation $U_t - U_{xx} - U_{txx} + UU_x = 0$ and its traveling kink solutions, connecting two end states $U_->U_+$. Adapting the spectral-energy framework of \cite{BBHY} for the KdV-Burgers equation to the present pseudo-parabolic setting, we show that the kinks are asymptotically stable with asymptotic phase under arbitrarily large perturbations, with the explicit algebraic rate $(1+t)^{-1/2}$ in $H^1$ (and hence in $L^p$, $2\leq p\leq\infty$), as well as algebraic rates in $W^{1,r}$, $1<r<2$. This holds provided that an associated Schr\"odinger operator $\cl$ has precisely one negative eigenvalue and that a sign condition on a related inner product is satisfied. We then verify these hypotheses numerically. After a Galilean change of variables, the problem depends on the two parameters $d=\f{U_-^2-U_+^2}{4}$ and $\la=\f{U_- - U_+}{2}$. We find that $\cl$ has precisely one negative eigenvalue if and only if $|d|<d_c=4.09656\ldots$, in agreement with the threshold $4.096$ computed in \cite{BBHY}, while the sign condition holds if and only if $\la<\la^*(d)$, for an explicitly computed function $\la^*$ with $\la^*(0)=\sqrt{5}$ and $\la^*(d)\to 0$ as $|d|\to d_c$. In particular, both hypotheses hold whenever $|U_-^2-U_+^2|\leq 9.28$ and $U_- - U_+<2\sqrt{5}$.
\end{abstract}
\maketitle
\section{Introduction}

This paper is devoted to the study of asymptotic stability of traveling front (kink) solutions 
of the Benjamin--Bona--Mahony--Burgers (BBM-Burgers) equation,
\begin{equation}\label{eq:U}
  U_t - U_{xx} - U_{txx} + U\,U_x = 0, \qquad t>0,\ x\in \mathbb{R},
\end{equation}
with heteroclinic boundary conditions
\[
  U(-\infty) = U_-, \qquad U(+\infty) = U_+, \qquad U_- > U_+.
\]
Equation~\eqref{eq:U} is a canonical dispersive--diffusive model for nonlinear wave propagation,
in which the pseudo-parabolic term $-U_{txx}$ provides regularization of both the time evolution
and the dispersion. It arises in the study of long surface waves in channels, and is closely
related to the classical Korteweg--de Vries--Burgers (KdVB) equation
\begin{equation}\label{eq:KdVB}
  u_t + u u_x + \delta u_{xxx} - \varepsilon u_{xx} = 0,
\end{equation}
which has been an important model for the interplay of nonlinearity, viscosity, and dispersion
since the work of Su--Gardner and Bona--Schonbek~\cite{BS85}.

\subsection{Background and motivation}

The stability theory for traveling front solutions of dispersive--diffusive equations has a long
and rich history. For the KdVB equation~\eqref{eq:KdVB}, the existence of traveling wave
solutions --- both monotone and oscillatory, depending on the ratio $\delta/\varepsilon^2$ ---
was established by Bona--Schonbek~\cite{BS85}.
The first nonlinear stability result for these waves is due to Pego~\cite{Pego}, who in 1985
proved asymptotic stability of monotone shock profiles under \emph{small} perturbations,
using a combination of energy methods inspired by Goodman and Matsumura--Nishihara.
Subsequent perturbative arguments extended this to certain non-monotone profiles, but all
such results required the perturbation to be small.

Obtaining stability under large perturbations has proved considerably more difficult and
remained open for several decades. Very recently, Barker, Bronski, Hur, and Yang~\cite{BBHY}
achieved a major breakthrough for the KdVB equation. Their approach connects front stability
to the spectral theory of an associated Schr\"odinger operator: they prove asymptotic, 
nonlinear, and orbital stability of traveling fronts, under \emph{arbitrarily large} 
perturbations, provided that the linearized operator possesses precisely one negative 
eigenvalue (the ground state). Crucially, their result is independent of the monotonicity 
of the profile, covering both monotone and oscillatory fronts, and requires only that the 
initial perturbation lies in $L^2(\mathbb{R})$.

Complementing this, Stanislavova and Stefanov~\cite{SS} subsequently extended the 
results of~\cite{BBHY} for the KdVB equation and related dispersive--diffusive models, 
by establishing \emph{explicit algebraic rates of convergence} as $t\to\infty$.
Specifically, they proved that the $L^2$-distance from the solution to the (shifted) front
decays at rate $t^{-1/2}$, for large initial perturbations with $u_0 - \varphi \in L^2(\mathbb{R})$,
by bootstrapping additional energy estimates from the base stability framework of~\cite{BBHY}.
Most recently, Chen, Eun, Kang, and Shen~\cite{CEKS} established an $L^2$-contraction 
property for the viscous-dispersive shocks of KdVB under arbitrarily large perturbations via 
an energy method (the $a$-contraction with shifts), obtaining uniform stability estimates with 
respect to the viscosity and dispersion coefficients and justifying zero viscosity-dispersion limits.

The goal of this paper is to carry out an analogous global stability program for the BBM-Burgers
equation~\eqref{eq:U}. We adopt and adapt the spectral--energy framework of Barker--Bronski--Hur--Yang~\cite{BBHY}, suitably modified to reflect the pseudo-parabolic structure of~\eqref{eq:U}.
The key structural difference from KdVB is the presence of the mixed term $-U_{txx}$, which
alters both the natural energy space (from $L^2$ to $H^1$) and the form of the linearized
operator. Specifically, the stability analysis reduces to the coercivity of a
Schr\"odinger-type operator $\bar{\mathcal{L}} = -\bar\nu\partial_{xx} + \frac{1}{2}\phi'$,
together with a suitable modulation condition involving the direction $\phi' - \lambda^2\phi'''$,
which arises naturally from the pseudo-parabolic dispersion.

The main result (Theorem~\ref{theo:10} below) establishes asymptotic stability with
asymptotic phase for all large perturbations in $H^1$, with the explicit algebraic rate
$\|V(t,\cdot) - \phi(\cdot+\sigma(t))\|_{H^1} \leq C \|V_0 - \phi\|_{H^1} (1+t)^{-1/4}$,
under the same spectral hypothesis as in~\cite{BBHY} adapted to this setting.
As a byproduct, we also obtain the algebraic rates of~\cite{SS} directly within our
framework, without needing to appeal separately to the base stability result.

The paper is organized as follows. In the remainder of this section, we perform the
Galilean reduction to normalized end states and classify the stationary kinks.
Section~\ref{sec:prelim} collects the functional-analytic preliminaries on constrained
Morse indices and rank-one perturbations of self-adjoint operators.
The proof of the main theorem is carried out in Section~\ref{sec:proof}.

In order to simplify matters, we now make use of the Galilean invariance of the problem.
\subsection{Galilean reduction to end states $V_\pm=\mp 1$}
Let $c, \la$ be two constants, to be determined momentarily. Also, let  $V$ be  a new unknown function, introduced as follows 
\[
U(t,x) := c\lambda + \lambda\,V(\lambda^2 t,\;\lambda x - c\lambda^2 t).
\]
By the chain rule, we compute various derivatives and input the result in \eqref{eq:U}. We obtain 
\begin{equation}
	\label{eq:Vscaled}
	V_t -  V_{xx} - \lambda^2 V_{txx} + c\lambda^2 V_{xxx} + c V_x + V V_x = 0.
\end{equation}
Moreover, the end states satisfy
\[
V_\pm = \frac{U_\pm}{\lambda}-c.
\]
If we normalize to
$
V_- = 1, \ V_+ = -1,
$
then
\[
c\lambda+\lambda = U_-,
\qquad
c\lambda-\lambda = U_+,
\]
whence
\begin{equation}
	\label{c:29}
	\lambda=\frac{U_- - U_+}{2},
	\qquad
	c=\frac{U_- + U_+}{U_- - U_+}.
\end{equation}

So, if we consider the normalized equation
\begin{equation}\label{eq:Vmodel}
	\begin{cases}
		V_t -  V_{xx} - \lambda^2 V_{txx} + c\lambda^2 V_{xxx} + V V_x = 0, t>0, x\in \rone \\[2mm]
		V(-\infty)=1,\quad V(+\infty)=-1.
	\end{cases}
\end{equation}
we have a one to one correspondence with \eqref{eq:U}. For example, a stationary kink solution of \eqref{eq:Vmodel}, corresponds to a traveling kink of \eqref{eq:U}, with speed $c\la$.  So  it suffices to work with \eqref{eq:Vmodel}. 
\subsection{Stationary kinks - the Rankine-Hugoniot condition}
We now show that all traveling kinks of \eqref{eq:Vmodel} must be stationary. 
\begin{proposition}
	\label{prop:10} 
	Suppose that $\phi(x-\mu t)$ is a solution of \eqref{eq:Vmodel}. Then, $\mu=0$ and 
	\begin{equation}\label{eq:phi_final}
		-c\lambda^2\phi'' + \phi' - \frac{\phi^2-1}{2} = 0,
		\qquad \phi(\pm \infty)=\mp 1.
	\end{equation}
\end{proposition}
\begin{proof}
	The proof is classical and elementary. Let \(V(t,x)=\phi(\xi)\) with \(\xi=x-\mu t\). Then,  substitution into \eqref{eq:Vmodel} gives
	\begin{equation}\label{eq:tw}
		-\mu \phi' - \phi'' + \lambda^2 \mu\,\phi''' + c\lambda^2\phi''' + \phi\phi' = 0.
	\end{equation}
	
	Integrating over $\rone$  yields 
	\[
	-\mu(\phi_+-\phi_-)+\frac12(\phi_+^2-\phi_-^2)=0,
	\]
	whence $\mu=\f{\phi_+ + \phi_-}{2}=0$. 
As we focus on stationary kinks, 
\begin{equation}
	\label{eq:phi_ode}
	\phi\phi' = \phi'' - c\lambda^2\phi'''.
\end{equation}
Integrating once,
\begin{equation}\label{eq:phi_int}
	\phi' - c\lambda^2\phi'' = \frac{\phi^2}{2} - k.
\end{equation}
Since $  \phi(-\infty)=1,\ \phi(+\infty)=-1$, it follows that  \(k=\tfrac12\), yielding \eqref{eq:phi_final}. 
\end{proof}
The following result is standard and it can be found for example  in \cite{BRS, BS85}. 
\begin{proposition}
	\label{prop:20} 
	Suppose $\la>0, c\in \rone$. Then, the equation \eqref{eq:phi_final} has an unique solution. Moreover, such solution is monotone decaying, if and only if $|c| \la^2<\f{1}{4}$. 
\end{proposition}

\subsection{Main result}

\begin{theorem}
	\label{theo:10} 
	Let $\phi$ be a solution of \eqref{eq:phi_final}. Assume in addition that for some $\nu: 0<\nu<1$, 
	\begin{itemize}
		\item $\bar{\cl}=-\nu \p_{xx}+\f{1}{2}\phi'$ has precisely one negative eigenvalue 
		\item 	
		\begin{equation}
			\label{e:20} 
			\dpr{\bar{\cl}^{-1} [\phi'-\lambda^{2}\phi''']}{\phi'-\lambda^{2}\phi'''}<0.
		\end{equation}
	\end{itemize}
 Then, the BBM-Burger equation \eqref{eq:Vmodel} is globally stable with asymptotic phase. That is, there exists a smooth function $\si(t)$, so that for all (large) initial data $V_0\in H^2\cap H^1(|x| dx)$ in \eqref{eq:Vmodel}, one has a global solution $V(t)$, so that for all $t>0$, 
 \begin{equation}
 	\label{500} 
 	 \|V(t,\cdot)-\phi(\cdot+\si(t))\|_{H^1(\rone)}\leq C \f{\|V_0-\phi\|_{H^2\cap H^1(|x| dx)}}{ (1+t)^{\f{1}{2}}}. 
 \end{equation}
 for some absolute $C$.Moreover, for every $r: 1<r<2$ and every $\de>0$, there is $C_\de>0$, so that  
  \begin{equation}
 	\label{501} 
 	\|V(t,\cdot)-\phi(\cdot+\si(t))\|_{W^{1,r}(\rone)}\leq C_\de  \f{\|V_0-\phi\|_{H^2\cap H^1(|x| dx)}}{ (1+t)^{1-\f{1}{r}-\de}}. 
 \end{equation}
\end{theorem}

\section{Preliminaries}
\label{sec:prelim}

For a self-adjoint operator $L$, bounded from below, define the Morse index 
$$
n(L)=\# \{\la\in \si_{p.p.}(L): \la<0\}.
$$
\subsection{Morse index for constrained operators} 
The question for determining the Morse index for an operator constrained on a subspace $S$ of a Hilbert space $H$,  is an important one, both from theoretical and practical perspective. Specifically, for a subspace $S\subset H$, let $P_S$ be the associated (symmetric) orthogonal projection onto $S$, and consider $L|_{S}:=P_S L P_S$. Then, one is concerned with the number of negative e-values of the newly restricted operator or $n(L|_{S})$. While clearly $n(L|_{S})\leq n(L)$, finding the exact number will depend both on $L$ and $S$. 

The following result solves the problem, when $S$ is a finite codimension subspace. Specifically, one might find it in  \cite{GP}, p. 113, as Theorem 3.2, see also Cuccagna-Pelinovsky-Vougalter, \cite{CPV} and the book by Geyer-Pelinovsly, \cite{GP}. 
\begin{theorem}[Grillakis-Shatah-Strauss, \cite{GSS}; Cuccagna-Pelinovsky-Vougalter, \cite{CPV}]
	\label{theo:101} 
	
	Let $L$ be a self-adjoint operator, acting on a Hilbert space $H: D(L)\subset H$, so that $\si(L)\cap (-\infty, \delta)$ consists of  finitely many eigenvalues. Let $\{w_1, \ldots, w_N\}\subset H$ is a family of linearly independent vectors. Introduce the symmetric matrix, defined in a left open neighborhood of zero, 
	$$
	A(\la):=\{\dpr{L-\la)^{-1} w_i}{w_j}\}_{i,j=1,N}, \la\in (-\de, 0).
	$$
	Let $n_0, z_0$ be the number of negative (zero respetively) eigenvalues of $A(\la)$ as $\la\to 0-$. Then, 
	\begin{equation}
		\label{101} 
		n(L|_{span\{w_1, \ldots, w_N\}^\perp})=n(L)-n_0-z_0.
	\end{equation}
	In particular, assuming that $Ker(L)\perp span\{w_1, \ldots, w_N\}$, then $z_0=0$  and  
	\begin{equation}
		\label{201} 
		n(L|_{span\{w_1, \ldots, w_N\}^\perp})=n(L)-n_0,
	\end{equation}
	where $n_0=n(A(0))=n(\{\dpr{L^{-1} w_i}{w_j}\}_{i,j=1,N})$. 
\end{theorem}
A useful corollary in the case of co-dimension one subspaces, which is the main interest herein, is as follows. 
\begin{corollary}
	\label{cor:L1}
	Assume $L=L^*$ and $\de>0$, so that $\si(L)\cap (-\infty, \delta)$ consists of finitely many eigenvalues. Let $w\perp Ker(L)$. Then,
	\begin{equation}
		\label{202} 
		n(L|_{\{w\}^\perp})=n(L)-n(\dpr{L^{-1} w}{w}). 
	\end{equation}
\end{corollary}

\subsection{Eventual positivity of rank one perturbations}
Let $\eta_0\neq 0, \eta_0\in H: \|\eta_0\|=1$. We consider rank one perturbation of $L$ in the form 
$$
L_\ga:=L+\ga \dpr{\cdot}{\eta_0}\eta_0.
$$
Clearly, the quadratic form is 
$$
Q_\ga(u,u)=\dpr{L_\ga u}{u}=\dpr{L u}{u}+\ga |\dpr{u}{\eta_0}|^2, 
$$
whence $\ga\to L_\ga$ is a non-decreasing function, in the partial ordering of self-adjoint operators. 
\begin{definition}
	\label{defi:10} 
	We say that $L_\ga$ is eventually positive, if there exists $\ga_0>0$, so that for all $\ga>\ga_0$, $L_\ga\geq 0$. 
\end{definition}

We have the following characterization of eventual positivity. 
\begin{proposition}
	\label{prop:101} 
	Assume that $\eta_0\perp Ker(L)$ and also $L$ has a negative point spectrum. Then, $L_\ga$ is eventually positive \underline{if and only if} 
	\begin{enumerate}
		\item $n(L)=1$, 
		\item $\dpr{L^{-1}\eta_0}{\eta_0}<0$. 
	\end{enumerate}
\end{proposition}
\begin{proof}
	Assume first that $L_\ga\geq 0$ for some positive $\ga$. Thus, we must have $\dpr{L u}{u}\geq 0$ for each $u\perp \eta_0$. It follows that 
	$L|_{\eta_0^\perp}\geq 0$. 
	By the Rayleigh–Ritz theorem, it follows that $n(L)\leq 1$.  But since $n(L)\geq 1$ by the assumptions, it follows $n(L)=1$. 
	
	By Theorem \ref{theo:101}, as $L_{\eta_0^\perp}\geq 0$, 
	$$
	0=n(L_{\eta_0^\perp})=n(L)-n(\dpr{L^{-1}\eta_0}{\eta_0})=1-n(\dpr{L^{-1}\eta_0}{\eta_0}).
	$$
	 So, $\dpr{L^{-1}\eta_0}{\eta_0}<0$. 
	 
	 Conversely, let $n(L)=1$, $\dpr{L^{-1}\eta_0}{\eta_0}<0$. Consider the continuous function 
	 $$
	 m(\ga)=\inf_{\|u\|=1} \dpr{L_\ga u}{u},
	 $$
	 which calculates the bottom eigenvalue of $L_\ga$.  By continuity, we have that $L=L_0$ has a negative eigenvalue, so $m(0)<0$ and the e-value $m(\ga)$ of $L_\ga$ increases with $\ga$. 
	 
	 Let  $\ga_0:=-\f{1}{\dpr{L^{-1}\eta_0}{\eta_0}}>0$. We claim that $q_0:=L^{-1} \eta_0$ is a zero eigenfunction for $L_{\ga_0}$. Indeed, 
	 $$
	 L_{\ga_0} q_0= Lq + \ga_0 \dpr{q}{\eta_0}\eta_0= \eta_0-\f{1}{\dpr{L^{-1}\eta_0}{\eta_0}} \dpr{L^{-1}\eta_0}{\eta_0}\eta_0=0.
	 $$
	 As $n(L_\ga)\leq n(L)=1$ for all $\ga>0$, this means that the bottom of the spectrum of $L_{\ga_0}$ passes through zero at exactly $\ga_0$, and hence for all $\ga>\ga_0: L_\ga\geq L_{\ga_0}\geq 0$. 
\end{proof}

\section{Proof of Theorem \ref{theo:10}}
\label{sec:proof}
 
We introduce a decomposition of the solution of \eqref{eq:Vmodel}, in the form 
\[
V(t,x) = \phi(x+\sigma(t)) + q(t,x+\si(t)),
\]
where $\si$ is a function to be determined dynamically. 
\subsection{Initial energy estimates and orbital stability}
Substituting into \eqref{eq:Vmodel}, using the fact that $\phi$ solves the standing kink equation, and applying \eqref{eq:phi_ode} to simplify, we obtain
\begin{equation}
	\label{eq:q}
	q_t +\si'q_x-  q_{xx} - \lambda^2 (q_{txx} +(\si'-c)q_{xxx})
	+ q q_x + (\phi q)_x
	+ \sigma'(t)\bigl(\phi' - \lambda^2\phi'''\bigr)=0.
\end{equation}
Multiplying \eqref{eq:q} by $q$ and integrating over $\mathbb{R}$, we observe that many terms are exact derivatives and hence vanish upon integration. . Also, $\int q_x^2>0$. The remaining terms yield
\begin{equation}
	\label{eq:int_all_terms}
		\int_{\rone} q_t q
		-\lambda^2\int_{\R} q_{txx} q 
		+\int_{\R} q(\phi q)_x\, 
		+\sigma'(t)\int_{\R} \bigl(\phi' - \lambda^2\phi'''\bigr)q\, 
		\leq 0.
\end{equation}
Introducing the energy 
$$
	E(t):=\frac12\int_{\R}\bigl(q^2+\lambda^2 q_x^2\bigr) dx
$$
and simplifying the terms arising in the energy estimate \eqref{eq:int_all_terms} leads to 
$$
	E'(t)
	=
	-\int_{\R} q_x^2 
	-\frac12\int_{\R}\phi'\,q^2
	-\sigma'(t)\int_{\R}\bigl(\phi'- \lambda^2\phi'''\bigr)q 
$$
 Now, with some positive $\ga>0$, to be determined later, we make the choice 
 \begin{equation}
 	\label{218} 
 	 \si'(t):=
 	\gamma 
 	\int_{-\infty}^{\infty}
 	\left(
 	\phi' 
 	-\lambda^{2}\phi'''
 	\right)
 	q(x,t)\,dx, \ \ \ \si(0)=0.
 \end{equation}
Note that since 
$$
\left|\int_{-\infty}^{\infty}
\left(
\phi' 
-\lambda^{2}\phi''' 
\right)
q(x,t)\,dx\right|\leq \|\phi'-\la^2\phi'''\|_{L^2}\|q(t)\|_{L^2}
$$
the  ODE for $\si$, \eqref{218},  always has global solutions, for as long as $\|q(t)\|_{L^2}$ is bounded.  
With this, and after change of variables, $x\to x-\si(t)$,
\begin{equation}
	\label{e:10} 
		E'(t)
	= -\langle\,\mathcal{L}q,\,q\,\rangle
	-\gamma\left(
	\int_{-\infty}^{\infty}
	\left(\phi'-\lambda^{2}\phi'''\right)q\,dx
	\right)^{\!2}, 
\end{equation}
  and the Schr\"odinger operator\footnote{Note that $\lim_{|x|\to \infty} \phi'(x)=0$ herein}  $\cl$ is defined as 
$$
\mathcal{L} 
:= -\p _{xx} + \frac{1}{2}\phi'. 
$$
Some discussion is in order. Recall that any Schr\"odinger operator in the form $\ch=-\p_{xx}+V$, with the property that $\int_{\rone} V(s) dx< 0$ has necessarily a negative spectrum. This is indeed the case for $\cl$, as $\int_{-\infty}^{+\infty} \phi'(x) dx=-2$. So, $\cl$ has at least one negative eigenvalue. We shall however need to control $\int_0^\infty \|q_x\|^2 dt$. For this purpose, we borrow a bit from the second order term. Specifically, write \eqref{e:10}, for $0<\nu<1$,  as 
\begin{equation}
	\label{imp:10} 
	E'(t)+(1-\nu )\|q_x(t)\|^2=-\dpr{\cl  q}{q}-\gamma\left(
	\int_{-\infty}^{\infty}
	\left(\phi'-\lambda^{2}\phi'''\right)q\,dx
	\right)^{\!2}, 
\end{equation}
where $\bar{\cl}:=-\nu\p_x^2+\f{1}{2}\phi'$. 
The energy estimate \eqref{e:10} reveals however, that in order to ensure the eventual monotonicity of $E(t)$, it will suffice to take $\ga$ large enough, so that the rank-one perturbation 
$$
\bar{\cl}_\ga=\bar{\cl}+\ga \dpr{\cdot, \eta_0} \eta_0, \ \ \eta_0:=\phi'-\lambda^{2}\phi'''
$$
is eventually positive. Thus, by Proposition~\ref{prop:101}, we have shown the following.
\begin{proposition}
	\label{prop:204} 
	Suppose that for some $0<\nu<1$,  the operator $\bar{\cl}$ has $n(\bar{\cl})=1$, and   $\phi'-\lambda^{2}\phi'''\perp Ker(\bar{\cl})$. In addition,  it  satisfies the relation \eqref{e:20}. 
Then, for $\gamma > 0$ chosen sufficiently large (as in Proposition~\ref{prop:101}), we have that
\begin{equation}
	\label{310} 
	E(t)+  \int_0^t  \|q_x(\tau)\|^2 d\tau +   \int_0^t |\si'(\tau)|^2 d\tau \leq C_{\nu, \ga}  E(0).
\end{equation}
\end{proposition}
\begin{remark}
In particular, under condition~\eqref{e:20}, the energy $E(t)$ is a decreasing function of time. Moreover, the following uniform bounds hold:
\begin{eqnarray}
	\label{300}
	& &	\|q(t)\|^2+\la^2\|q_x(t)\|^2\leq \|q_0\|^2+\la^2\|q'_0\|^2, \\
	& &	\label{312} 
	\int_0^\infty \|q_x(\tau)\|^2 d\tau\leq \f{\|q_0\|^2+\la^2\|q'_0\|^2}{1-\nu} 
\end{eqnarray}
\end{remark}

\subsection{Estimates for higher order Sobolev norms}

Multiplying \eqref{eq:q} by $q_{xx}$ and integrating, we obtain\footnote{In all terms below, the functions $\phi$ and its derivatives are evaluated at $x+\si(t)$.} 
\begin{eqnarray*}
	\frac{1}{2}\frac{d}{dt}
	\int_{-\infty}^{\infty}
	\left( q_x^2 + \lambda^2 q_{xx}^2 \right) \, dx
	&= & - \int q_{xx}^2 \, dx  + \int q q_x q_{xx} \, dx
	+ \int (\phi q)_x  q_{xx} \, dx \notag \\
	&+&    \sigma'(t)
	\int (\phi' - \lambda^2 \phi''') q_{xx} \, dx  
\end{eqnarray*}
We have by Cauchy-Schwartz and $\|q\|_{L^\infty}\leq C (\|q\|_{L^2} \|q_x\|_{L^2})^{\f{1}{2}}$ and Young's inequality to estimate 
\begin{eqnarray*}
	\left|\int qq_xq_{xx}\,dx \right|  \leq   \left(\int q^2q_x^2\,dx\right)^{1/2} \cdot \left(\int q_{xx}^2\,dx\right)^{1/2} &\leq &  C \|q\|^{\f{1}{2}} \|q_x\|^{\f{3}{2}} \|q_{xx}\| \\
	&\leq &  \frac{1}{10}\|q_{xx}\|_{L^2}^2 + C \|q\|_{L^2}\|q_x\|_{L^2}^3
\end{eqnarray*}
Next,  integration by parts and Cauchy-Schwartz, 
\begin{eqnarray*}
	\left|\int (\phi q)_x  q_{xx} \right| &\leq & \left|\int \phi q_x q_{xx}\right|+  \left|\int \phi' q q_{xx}\right|\leq 2 \|\phi'\|_{L^\infty} \|q_x\|^2+ \|\phi''\|_{L^\infty} \|q\| \|q_x\|_{L^2}\\
	&\leq & C(\|q_x\|^2+\|q_x\|).
\end{eqnarray*}
where we have used the bound \eqref{300} in the last step.

\begin{eqnarray*} 
	\left|\sigma'(t)
	\int (\phi' - \lambda^2 \phi''') q_{xx} \, dx \right| &=& \gamma \left| \int(\phi' - \lambda^2\phi''') q\ \int(\phi'' - \lambda^2\phi^{IV})q_x \right|\\
	&\leq &  \ga \|\phi' - \lambda^2\phi'''\| \|q\| \|\phi'' - \lambda^2\phi^{IV}\| \|q_x\|\leq C \|q_x\|.
\end{eqnarray*}
Putting it all together, we obtain the bound 
\begin{equation}
	\label{400} 
	\f{d}{dt} \int (q_x^2+\la^2 q_{xx}^2) dx + \f{1}{2} \int q_{xx}^2 dx\leq C(\|q_x\|+\|q_x\|^3)  
\end{equation}
Next, we add $\f{1}{\la^2} \|q_x\|^2$, 
\begin{equation}
	\label{410} 
	\f{d}{dt} \int (q_x^2+\la^2 q_{xx}^2) dx+\f{1}{2 \la^2 } \int q_x^2+\la^2 q_{xx}^2 dx\leq C(\|q_x\|+\|q_x\|^2+\|q_x\|^3)  \leq C \|q_x\|,
\end{equation}
due to the bound \eqref{300}. Denoting $J(t):=\int q_x^2+\la^2 q_{xx}^2$, we have 
  for  $\mu:=\f{1}{2 \la^2 }>0$,  
\begin{equation}
	\label{420} 
	J'(t)+\mu J(t) \leq  C_1  \|q_x\|. 
\end{equation}
Multiplying by the integrating factor $e^{\mu t}$ and integrating yields for all $t>0$, 
\begin{equation}
	\label{430} 
	J(t)\leq e^{-\mu t} J(0) +C_1 \int_0^t e^{\mu(s-t)} \|q_x(s)\| ds.
\end{equation}
Clearly, we can estimatge by Cauchy-Schwartz
$$
 J(t)\leq J(0)+\left(\int_0^t  e^{2\mu(s-t)}ds\right)^{\f{1}{2}}  \left(\int_0^\infty \|q_x(s)\|^2 ds\right)^{\f{1}{2}}\leq C, 
$$
in view of the {\it a priori} estimate \eqref{312}. This gives an 
uniform-in-time bound for $\|q(t)\|_{H^2}$. 

If, on the other hand, we take the $L^2_t(0, +\infty)$ norm in  \eqref{430}, we obtain by Minkowski's inequality and Fubini's theorem,
\begin{eqnarray*}
	\|J\|_{L^2(0, +\infty)}\leq \f{J(0)}{\sqrt{\mu}}  + C_1 \int_0^\infty e^{-\mu s} \|q_x(\cdot-s)\|_{L^2_t(s, +\infty)}  ds\leq C \|q_0\|_{H^1}, 
\end{eqnarray*}
where we have used the $L^2_t(0,+\infty)$ bound \eqref{312}. 

Thus, we have shown the following Proposition. 
\begin{proposition}
	\label{prop:52}
	The solution $q$ obeys the  {\it a priori} bounds
	\begin{equation}
		\label{615} 
	\sup_{0<t<\infty} \|q(t)\|_{H^2}+	\left(	\int_0^\infty \|q_{xx}(t, \cdot)\|_{L^2}^2 dt\right)^{\f{1}{2}} \leq C \|q_0\|_{H^2}, 
	\end{equation}
\end{proposition}

\subsection{Weighted estimates}
In this section, we aim to prove additional estimates, that will help us control the decay of the solution $\|q(t, \cdot)\|_{L^2}$ and subsequently, all other norms.

Instead of controling $\|q\|_{L^p}$, we consider the weighted norms $\int |q(t,x)|^2 |x| dx$, which is more suitable for energy estimates in \eqref{eq:q}, while by H\"older's, we have 
that for every $p>1$, 
$$
\|q\|_{L^p(\rone)}\leq C_p (\|q\|_{L^2}+
\left(\int |q(t,x)|^2 |x| dx\right)^{1/2}. 
$$
 As we already control $\|q\|_{L^2}$ by \eqref{300}, it suffices to control $\int |q(t,x)|^2 |x| dx$.  
 
 So, we multiply the equation \eqref{eq:q} by $q|x|$ and integrate. 
 \begin{eqnarray*}
 	& & 	\f{1}{2} \p_t \int q^2 |x|dx  - 
 	\int q_{xx} q|x|  +\si' \int q_x q|x|- \lambda^2 (\int q_{txx}q|x| +(\si'-c)  \int q_{xxx} q|x|) \\
 	&+& 
 \int (q q_x+ (\phi q)_x) q|x|
 	+ \sigma' \int (\phi' - \lambda^2\phi''') q|x|=0
 \end{eqnarray*}
We have, after integration by parts, H\"older's and Gagliardo-Nirenberg
\begin{eqnarray*}
	-\int q_{xx} q |x| dx &= & \int |x| q_x^2  dx + \int_{-\infty}^\infty  q_x q sgn(x) dx 
	\geq -q^2(t,0)\geq -\|q(t, \cdot)\|_{L^\infty}^2, \\
		\left| \si' \int q_x q |x| dx \right| &=& \left| \f{\si'}{2}  \int q^2 sgn(x)   dx \right| \leq C |\si' (t)| \|q(t, \cdot)\|_{L^2}^2\leq  C |\si'(t)| \|q(t, \cdot)\|_{L^2}\\ 
		-\la^2 \int q_{txx}q|x| &=&   \f{\la^2}{2}\p_t \int q_x^2 |x| dx - 2 q_t(0) q(0)-\int_0^\infty q_t q_x + \int_{-\infty}^0 q_t q_x \\
		\left|	\si' \int (\phi'-\la^2\phi''') q |x| dx\right|&\leq& C |\si' (t)|  \|q(t, \cdot)\|_{L^2}, \\
		\left|\int q q_x q |x| dx\right|&=&\f{1}{3} \left|\int q^3 sgn(x)dx\right|
		\leq C \|q(t, \cdot)\|_{L^3}^3 	\leq  C \|q_x(t, \cdot)\|_{L^2}^{\f{1}{2}} 
		\|q(t, \cdot)\|_{L^2}^{\f{5}{2}}. 
\end{eqnarray*}
Next, 
$$
\int \phi_x q^2 |x| dx\geq -\|q(t, \cdot)\|_{L^\infty}^2 \int |\phi_x(x)|  |x| dx =-C \|q(t, \cdot)\|_{L^\infty}^2. 
$$
and  
\begin{eqnarray*}
	& & 
	\int \phi q_x q |x| dx=-\f{1}{2}   \left( \int \phi_x(x) q^2(x) |x| dx + \int \phi(x) q^2(t,x) sgn(x) dx \right)\geq \\
	& & \geq  - C  \|q(t, \cdot)\|_{L^\infty}^2-\f{1}{2}\int \phi(x) q^2(t,x) sgn(x) dx 
\end{eqnarray*}
Note that  as $\lim_{x\to \pm \infty} -\phi(x)sgn(x)=1$, we have that there exists $A>0$, so that for all $x: |x|>A$, $-\phi(x)sgn(x)>\f{1}{2}$. Thus, we further estimate 
\begin{eqnarray*}
	& & 	-\f{1}{2}\int \phi(x) q^2(t,x) sgn(x) dx> -\f{1}{2}\int_{|x|>A}  \phi(x) q^2(t,x) sgn(x) dx - C \|q\|_{L^\infty}^2    \\
	&\geq & \f{1}{4} \int_{|x|>A} q^2(t,x) dx- C \|q\|_{L^\infty}^2   \geq    \f{1}{4} \int q^2(t,x) dx - C  \|q(t, \cdot)\|_{L^\infty}^2, 
\end{eqnarray*}
Finally, for the term $\int v_{xxx} v |x| dx$, we have 
$$
\left|\int q_{xxx} q |x| dx \right|= \left| \f{1}{2} \int (q_x)^2 sgn(x) - \int q_{xx} q sgn(x) dx \right| \leq 
2 |q(0)| |q_x(0)| + C \|q_x(t, \cdot)\|_{L^2}^2. 
$$
Putting it all together, 
we obtain
\begin{eqnarray*}
	& & 	 \f{1}{2} \p_t   \int (q^2+\la^2 q_x^2) |x| dx+  \f{1}{4} \int q^2(t,x) dx \leq \\
	&\leq & C( |\si' (t)| \|q(t, \cdot)\|_{L^2}+ 
	\|q\|_{L^\infty} (\|q_x\|_{L^\infty}+\|q_t\|_{L^\infty})+\|q_t\|_{L^2} \|q_x\|_{L^2}+\|q\|_{L^\infty}^2)+ \\
	&+& C( \|q_x(t, \cdot)\|_{L^2}^2+\|q_x(t, \cdot)\|_{L^2} \|q(t, \cdot)\|_{L^2}+
	\|q_x(t, \cdot)\|_{L^2}^{\f{1}{2}} 
	\|q(t, \cdot)\|_{L^2}^{\f{5}{2}}).  
\end{eqnarray*}
We need the following technical lemma. 
\begin{lemma}
	\label{le:045}
	The solution $q$ satisfies the {\it a priori}  estimates 
	\begin{eqnarray}
		\label{610} 
	& & 	\|q_t\|_{L^2}+\|q_t\|_{L^\infty}\leq C(\|q_{xx}\|_{L^2}+\|q_x\|_{L^2}+\|q\|_{L^\infty}+|\si'(t)|),
	\end{eqnarray}
where $C$ depends on the $\|q_0\|_{H^1}$. 
\end{lemma}
\begin{proof}
	Collecting the terms containing $q_t$, we can write the equation \eqref{eq:q} as follows 
	\begin{equation}
		\label{620} 
		q_t+(1-\la^2\p_{xx})^{-1}\left[\si'q_x-  q_{xx} - \lambda^2 (\si'-c)q_{xxx}
		+ q q_x + (\phi q)_x
		+ \sigma'(t)\bigl(\phi' - \lambda^2\phi'''\bigr)\right]=0. 
	\end{equation}
Estimating directly, an taking into account the mapping properties of $(1-\la^2\p_{xx})^{-1}$ and $\p_x (1-\la^2\p_{xx})^{-1}$, H\"older's inequality and the various {\it a priori} estimates from \eqref{300},  we have 
\begin{eqnarray*}
& & 	\|q_t\|_{L^2}\leq C (\|q_x\|_{L^2}+\|q\|_{L^\infty}+|\si'(t)|)\\
	& & 	\|q_t\|_{L^\infty}\leq C (\|q_x\|_{L^\infty}+\|q\|_{L^\infty}+|\si'(t)|)\leq C(\|q_{xx}\|_{L^2}^{\f{1}{2}} \|q_{x}\|_{L^2}^{\f{1}{2}}+\|q\|_{L^\infty}+|\si'(t)|)
\end{eqnarray*}
Combining all of these estimates together implies  \eqref{610}. 
\end{proof}
Using the bound \eqref{610} on the right-hand side of  the energy estimate for 
$\int (q^2+\la^2 q_x^2)|x|dx$, we obtain 
\begin{eqnarray*}
 & & |\si' (t)| \|q(t, \cdot)\|_{L^2}\leq \f{1}{100} \|q(t, \cdot)\|_{L^2}^2+C |\si' (t)|^2\\
 & &  
	\|q\|_{L^\infty} (\|q_x\|_{L^\infty}+\|q_t\|_{L^\infty})\leq \f{1}{100}\|q\|_{L^2}^2 + C(|\si' (t)|^2+\|q_x\|_{L^2}^2+\|q_{xx}\|_{L^2}^2)\\
	& & \|q_t\|_{L^2} \|q_x\|_{L^2}+\|q\|_{L^\infty}^2+\|q_x(t, \cdot)\|_{L^2}^2 \leq \f{1}{100}\|q\|_{L^2}^2 + C(|\si' (t)|^2+\|q_x\|_{L^2}^2+\|q_{xx}\|_{L^2}^2) \\
	& & \|q_x(t, \cdot)\|_{L^2} \|q(t, \cdot)\|_{L^2}+
	\|q_x(t, \cdot)\|_{L^2}^{\f{1}{2}} 
	\|q(t, \cdot)\|_{L^2}^{\f{5}{2}}\leq \f{1}{100}\|q\|_{L^2}^2 + C(|\si' (t)|^2+\|q_x\|_{L^2}^2+\|q_{xx}\|_{L^2}^2), 
\end{eqnarray*}
where we have used Cauchy-Schwartz, Young's inequalities, the  {\it a priori} bound \eqref{300} and repeatedly, the Gagliardo-Nirenberg bound
\begin{eqnarray*}
	 & & \|q(t, \cdot)\|_{L^\infty}^2 \leq C\|q_x(t, \cdot)\|_{L^2} \|q(t, \cdot)\|_{L^2} \\
	 & & \|q_x(t, \cdot)\|_{L^\infty}^2 \leq C\|q_x(t, \cdot)\|_{L^2} 
	 \|q_{xx}(t, \cdot)\|_{L^2}
	\end{eqnarray*}
Plugging all this in the energy estimate results in the newly simplified version,
$$
		 \f{1}{2} \p_t   \int (q^2+\la^2 q_x^2) |x| dx+  \f{\|q\|_{L^2}^2}{4} \leq \f{\|q\|_{L^2}^2}{8}+ C(|\si' (t)|^2+\|q_x\|_{L^2}^2+\|q_{xx}\|_{L^2}^2). 
$$
As we can hide the $\|q\|_{L^2}^2$, the result is 
\begin{equation}
	\label{640} 
4 \p_t   \int (q^2+\la^2 q_x^2) |x| dx+  \|q\|_{L^2}^2 \leq   C(|\si' (t)|^2+\|q_x\|_{L^2}^2+\|q_{xx}\|_{L^2}^2). 
\end{equation}
Clearly, the right-hand side is square integrable in time, by the {\it a priori} estimates \eqref{310}, \eqref{312} and \eqref{615}. We conclude that 
\begin{equation}
	\label{650} 
	\sup_{0<t<\infty}  \int (q^2(t,x)+\la^2 q_x^2(t,x)) |x| dx+\int_0^\infty \|q(t, \cdot)\|_{L^2}^2 dt \leq C (\|q_0\|_{H^2}^2+ \|q_0\|_{H^1(|x|dx)}^2). 
\end{equation}
This last estimate has several consequences. First, by using the fact that $E(t)$ is decreasing, we have by \eqref{650}and \eqref{312} that 
$$
t E(t)\leq \int_0^t E(t)\leq C \int_0^\infty (\|q(s, \cdot)\|_{L^2}^2+\|q_x(s, \cdot)\|_{L^2}^2) ds \leq C (\|q_0\|_{H^2}^2+ \|q_0\|_{H^1(|x|dx)}^2). 
$$
As a result, 
$$
\|q(t, \cdot)\|_{H^1}^2\leq C E(t)\leq C (\|q_0\|_{H^2}^2+ \|q_0\|_{H^1(|x|dx)}^2) t^{-1},
$$
 which is 
\eqref{500}. 

Moreover, the uniform in time bound on the weighted norm in \eqref{650} implies by H\"older's that for any $1<p<2$, we have 
$$
\|q(t, \cdot)\|_{W^{1,p}}\leq C_p  \left(\int (q^2(t,x)+\la^2 q_x^2(t,x)) |x| dx\right)^{\f{1}{2}} + \|q\|_{H^1} \leq C \|q_0\|_{H^2\cap H^1(|x|dx)}. 
$$
It follows in particular by Gagliardo-Nirenberg's inequality that for every $r\in (1,2)$, we can find a $p:1<p<r<2$, so that 
\begin{equation}
	\label{651}
\|q(t, \cdot)\|_{L^r}\leq C \|q(t, \cdot)\|_{L^p}^{1-\theta} \|q(t, \cdot)\|_{L^2}^{\theta}\leq C_p t^{-\f{\theta}{2}}. 
\end{equation}
where $\f{1}{r}=\f{1-\theta}{p}+\f{\theta}{2}$. Given that $p$ can be selected arbitrarily close to $1$, we may clearly select $\theta$ as close to $2(1-\f{1}{r})$. Thus, the decay rate in \eqref{651} is in the form 
$$
\|q(t, \cdot)\|_{L^r} \leq \f{C_\de}{(1+t)^{1-\f{1}{r}-\de}}
$$
for every $\de>0$. 

\section{Numerics}
\label{sec:4}

In this section, we verify numerically the condition \eqref{e:20}. Instead of $\bar{\cl}$, we work with the operator
\begin{equation}
	\label{n:10}
	\cl=-\p_{xx}+\f{1}{2}\phi',
\end{equation}
which corresponds to the value $\nu=1$ and it is close to $\bar{\cl}$ for $\nu$ close to $1$. We comment on this choice in the Remark at the end of the section.

Since $\phi'$ decays exponentially at $\pm \infty$, we have $\si_{ess}(\cl)=[0, \infty)$, so $0$ is the edge of the essential spectrum and $\cl^{-1}$ is not a bounded operator on $L^2(\rone)$. For an exponentially decaying function $f$, we define $\cl^{-1} f$ as the unique {\it bounded} solution $u$ of $\cl u=f$. Such a solution exists and it is unique, provided $\cl$ does not have a zero resonance (i.e. there is no non-trivial bounded solution of $\cl u=0$), and in this case
$$
\cl^{-1} f=\lim_{\ka\to 0+} (\cl+\ka^2)^{-1} f,
$$
Note that $u=\cl^{-1} f$ does not decay in general, but it converges to constants at $\pm \infty$, so that $\dpr{\cl^{-1} f}{f}$ is well-defined.

With this convention, the formula
$
\cl [1]=\f{1}{2}\phi'
$
implies
$
\cl^{-1}\phi'=2.
$
Since $$\dpr{2}{\phi'}=2(\phi(+\infty)-\phi(-\infty))=-4$$ and $$\dpr{2}{\phi'''}=2(\phi''(+\infty)-\phi''(-\infty))=0,$$ we obtain
\begin{eqnarray*}
	 \dpr{\cl^{-1}(\phi'-\la^2 \phi''')}{\phi'-\la^2 \phi'''}
	= \dpr{2}{\phi'}-2\la^2 \dpr{2}{\phi'''}+\la^4 \dpr{\cl^{-1} \phi'''}{\phi'''}=-4+\la^4 \dpr{\cl^{-1} \phi'''}{\phi'''}.
\end{eqnarray*}
So, it is enough to compute \begin{equation}
	\label{n:30}
	J(d):=\dpr{\cl^{-1} \phi_d'''}{\phi_d'''}.
\end{equation} where we introduced the parameter
$
d:=c\la^2,
$

All in all, the condition \eqref{e:20} (with $\nu=1$) is equivalent to $f(d,\la)<0$, where
\begin{equation}
	\label{n:40}
	f(d, \la):=\dpr{\cl^{-1}(\phi'-\la^2 \phi''')}{\phi'-\la^2 \phi'''}=-4+\la^4 J(d).
\end{equation}

So far, we have assumed that $d>0$. Note however that $c=\f{U_-+U_+}{U_- - U_+}$ may be negative, and so may $d$. This case reduces to the case $d>0$ and
\begin{equation}
	\label{n:35}
	n(\cl_{-d})=n(\cl_d), \qquad J(-d)=J(d).
\end{equation}
Hence, it suffices to consider $d>0$. The case $d=0$ corresponds to the Burgers kink $\phi_0=-\tanh\left(\f{x}{2}\right)$, which solves $\phi'=\f{\phi^2-1}{2}$. 

We first express $\phi''$ and $\phi'''$ in terms of $(\phi, \phi')$ via the profile equation in order to improve the numerical computations. Indeed, the profile equation gives
\begin{equation}
	\label{n:50}
	\phi''=\f{1}{d}\left(\phi'-\f{\phi^2-1}{2}\right).
\end{equation}
Differentiating the profile equation, we have $d\phi'''=\phi''-\phi\phi'$, whence
\begin{equation}
	\label{n:60}
	\phi'''=\f{1}{d}\left(\phi''-\phi\phi'\right)=\f{1}{d^2}\left(\phi'-\f{\phi^2-1}{2}\right)-\f{1}{d}\phi\phi'.
\end{equation}
Thus, $\phi'''$ is evaluated pointwise, with the same accuracy as $(\phi,\phi')$. Direct computation shows
$$
\cl[\phi']=-\phi'''+\f{1}{2}(\phi')^2,
$$
whence, with $g:=(\phi')^2$, we have $\phi'''=\f{1}{2} g-\cl[\phi']$. Since $\cl^{-1} \cl[\phi']=\phi'$, we obtain
\begin{eqnarray*}
	J(d) &=& \dpr{\cl^{-1}\left(\f{1}{2} g-\cl[\phi']\right)}{\f{1}{2} g-\cl[\phi']}= \\
	&=& \f{1}{4}\dpr{\cl^{-1} g}{g}-\dpr{\phi'}{g}+\dpr{\cl[\phi']}{\phi'}= \\
	&=& \f{1}{4}\dpr{\cl^{-1} g}{g}-\int (\phi')^3 dx+\int (\phi'')^2 dx+\f{1}{2}\int (\phi')^3 dx.
\end{eqnarray*}
That is,
\begin{equation}
	\label{n:70}
	J(d)=\f{1}{4}\dpr{\cl^{-1} [(\phi')^2]}{(\phi')^2}+\int (\phi'')^2 dx-\f{1}{2}\int (\phi')^3 dx.
\end{equation}
Using \eqref{n:50} for $\phi''$, we can rewrite \eqref{n:70} entirely in terms of $\phi$ and $\phi'$,
\begin{equation}
	\label{n:75}
	J(d)=\f{1}{4}\dpr{\cl^{-1} [(\phi')^2]}{(\phi')^2}+\f{1}{d^2}\int \left(\phi'-\f{\phi^2-1}{2}\right)^2 dx-\f{1}{2}\int (\phi')^3 dx.
\end{equation}
This is the form that we use in the computations, since $(\phi, \phi')$ is exactly what the shooting scheme below produces, and so no differentiation of the computed profile is needed. Note also that, in contrast with \eqref{n:30}, the right-hand side of \eqref{n:75} involves $\cl^{-1}$ only on the non-negative function $(\phi')^2$, while the remaining two terms are explicit integrals.

The first order system version of the profile equation reads as
$$
\begin{cases}
	\phi'=\psi \\ 
	\psi'=\f{1}{d}\left(\psi-\f{\phi^2-1}{2}\right).
\end{cases}
$$ 
The two equilibria $(\pm 1, 0)$ can be analyzed by linearization.
Around $\phi=1$, the characteristic equation has two roots with positive real parts
$$
r=\f{1\pm \sqrt{1-4d}}{2d}.
$$
Thus $(1,0)$ is a source, with a two dimensional unstable manifold. The roots are real for $d\leq \f{1}{4}$, while for $d>\f{1}{4}$, they are complex, $r=\f{1}{2d}\pm i\om$, $\om=\f{\sqrt{4d-1}}{2d}$. In the latter case,
\begin{equation}
	\label{n:80}
	\phi(x)\sim 1+A e^{\f{x}{2d}} \cos(\om x+\theta), \qquad x\to -\infty,
\end{equation}
for some $A\neq 0$, $\theta$, so the kink necessarily oscillates around $1$ as $x\to -\infty$. This is the transition at $d=\f{1}{4}$, in agreement with Proposition \ref{prop:20}. 
Linearizing around $\phi=-1$, we have the roots
$$
r_\pm=\f{1\pm \sqrt{1+4d}}{2d}, \qquad r_-<0<r_+,
$$
so $(-1,0)$ is a saddle, with a one dimensional stable manifold. The kink is the branch of this stable manifold lying in $\{\phi>-1\}$.

For the numerical computation of the kinks,  we apply the following shooting scheme. We start at $x=0$ on the linear approximation of the stable manifold,
$$
\phi(0)=-1+\eps, \ \ \phi'(0)=r_- \eps, \ \ \eps=10^{-10},
$$
and we integrate the system {\it backward} in $x$, by an explicit Runge-Kutta method of order 8. Near $(-1,0)$ the unwanted direction, corresponding to $r_+>0$, is damped backward in $x$, and $(1,0)$, being a source, is an attractor for the backward flow. For $x>0$, we extend the solution by its linear asymptotics $\phi(x)=-1+\eps e^{r_- x}$, which introduces an error of order $\eps^2$. Finally, we fix the translation invariance by requiring that $\phi(0)=0$ at the last zero of $\phi$ (for $d\leq \f{1}{4}$, $\phi$ is decreasing and this is the unique zero).

\begin{figure}[ht]
	\centering
	\includegraphics[width=\textwidth]{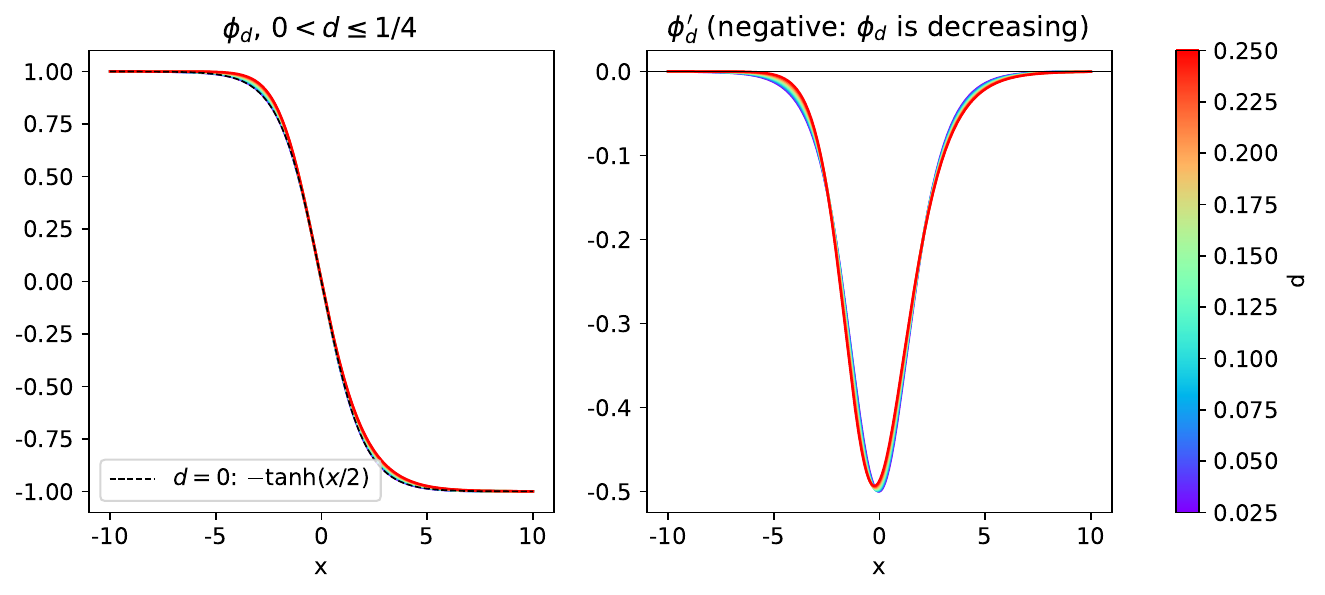}
	\caption{The monotone kinks $\phi_d$, $d=0.025, 0.05, \ldots, 0.25$ (violet to red). Left: the profiles, together with the Burgers kink $-\tanh(x/2)$ (dashed). Right: the derivatives $\phi_d'$, which are negative everywhere.}
	\label{fig:1}
\end{figure}

Figure \ref{fig:1} shows the profiles for $d=0.025, 0.05, \ldots, 0.25$, together with their derivatives. For $d\leq \f{1}{4}$, the computed kinks are monotonically decreasing. In fact, $\phi_d'<0$ everywhere. Note also that the profiles are very close to the Burgers kink $\phi_0=-\tanh\left(\f{x}{2}\right)$, and the minimum of $\phi_d'$ stays close to $\phi_0'(0)=-\f{1}{2}$.

For $d>\f{1}{4}$, the kink overshoots the value $1$. More precisely, by \eqref{n:80}, the kink has infinitely many local maxima for every $d>\f{1}{4}$, but their heights decay geometrically, with ratio
$$
\exp\left(-\f{1}{2d}\cdot \f{2\pi}{\om}\right)=\exp\left(-\f{2\pi}{\sqrt{4d-1}}\right).
$$
This ratio is extremely small right after the transition, so effectively only one bump is visible for $d$ close to $\f{1}{4}$, and more bumps become visible as $d$ increases. 
\newpage

\begin{figure}[ht]
	\centering
	\includegraphics[width=\textwidth]{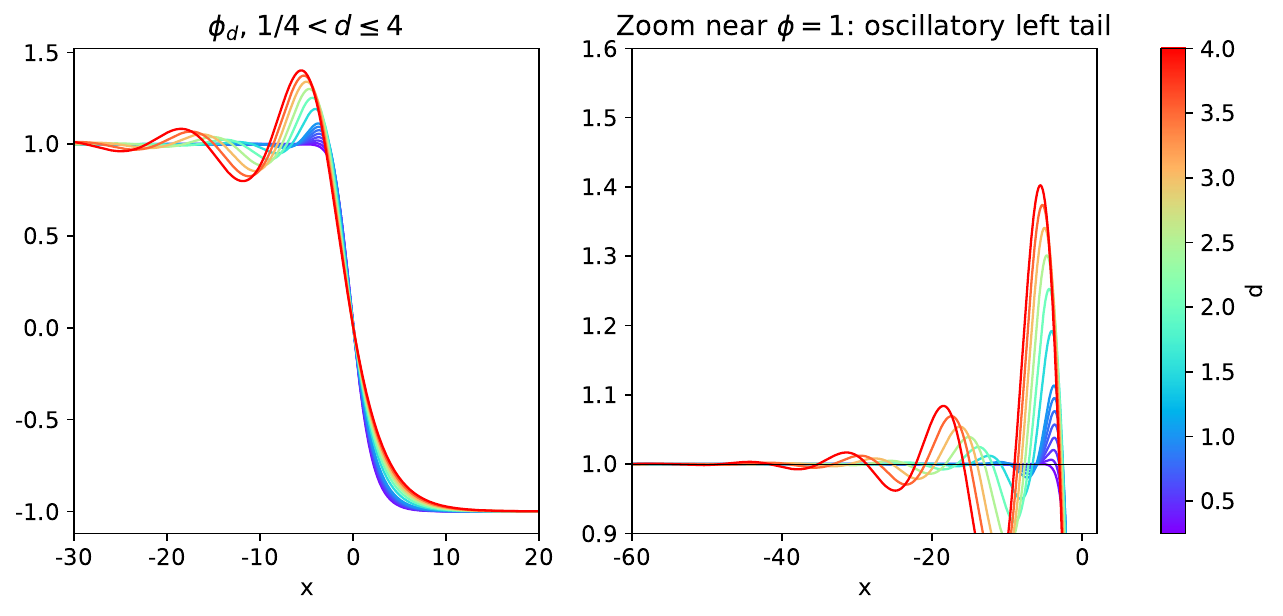}
	\caption{The non-monotone kinks $\phi_d$, $d=0.3, 0.4, \ldots, 1, 1.5, \ldots, 4$ (violet to red). Left: the profiles. Right: zoom near $\phi=1$, showing the oscillatory tail as $x\to -\infty$.}
	\label{fig:1b}
\end{figure}

The non-monotone kinks are shown in Figure \ref{fig:1b}, for $d=0.3, 0.4, \ldots, 1$ and $d=1.5, 2, \ldots, 4$. As $d$ increases, the first overshoot grows (we have $\max \phi_d-1=0.113, 0.253, 0.341, 0.402$ for $d=1, 2, 3, 4$ respectively), and the oscillatory tail becomes longer, in agreement with the slower decay rate $\f{1}{2d}$ in \eqref{n:80}.

Next we check the hypothesis $n(\cl)=1$ via the classical Sturm oscillation theorem, applied at the bottom of the essential spectrum. We state it in the form that we need.
\begin{lemma}
	\label{le:sturm}
	Let $V$ be a real-valued, continuous potential, with $|V(x)|\leq C e^{-a|x|}$ for some $a>0$, and let $u_0$ be the solution of
	$$
	-u_0''+V u_0=0, \qquad \lim_{x\to +\infty} u_0(x)=1, \ \ \lim_{x\to +\infty} u_0'(x)=0.
	$$
	Then, the limit $b:=\lim_{x\to -\infty} u_0'(x)$ exists, and $-\p_{xx}+V$ has a zero resonance if and only if $b=0$. Moreover, if $b\neq 0$, the number of negative eigenvalues of $-\p_{xx}+V$ is equal to the number of zeros of $u_0$ on $\rone$.
\end{lemma}
We apply Lemma \ref{le:sturm} with $V=\f{1}{2}\phi_d'$. Numerically, we integrate the equation $u_0''=\f{1}{2}\phi_d' u_0$ backward in $x$, together with the profile equation, starting from the same point $x=0$ on the stable manifold of $(-1,0)$, with $u_0(0)=1$, $u_0'(0)=0$. We then count the zeros of $u_0$ and compute $b(d)=u_0'(-T)$. 
The result is that $b(d)>0$ and $u_0$ has exactly one zero for $0<d<d_c$, while $b(d_c)=0$ and $b(d)<0$ for $d$ slightly larger than $d_c$, where
\begin{equation}
	\label{n:85}
	d_c=4.09656\ldots
\end{equation}
is computed by the bisection (Brent) method applied to $d\to b(d)$. 

Thus $n(\cl)=1$ for $0<d<d_c$, at $d=d_c$ a zero resonance appears, and for $d>d_c$ a second negative eigenvalue emerges from the bottom of the essential spectrum. Indeed, $u_0$ has two zeros for $d\in (d_c, 5]$. By \eqref{n:35}, the same holds for negative $d$, so that $n(\cl)=1$ exactly when $|d|<d_c$. This matches the threshold $\nu_c\approx 4.096$ found in \cite{BBHY} for the KdV-Burgers equation.

\begin{figure}[ht]
	\centering
	\includegraphics[width=\textwidth]{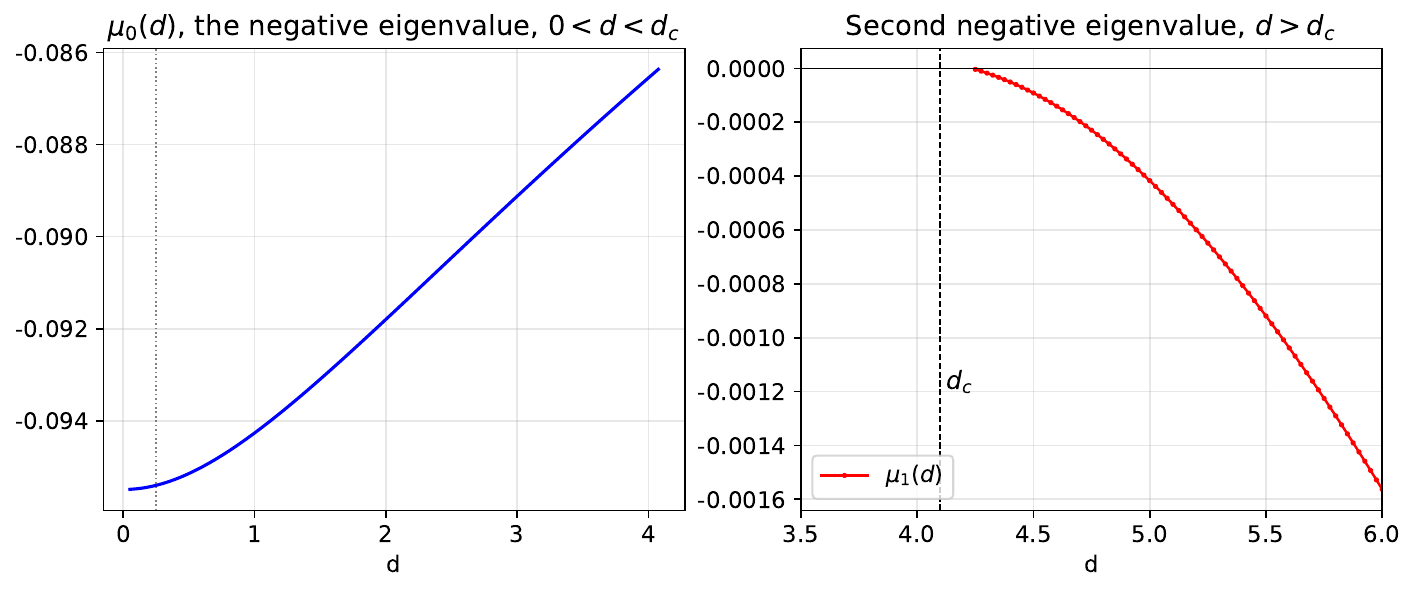}
	\caption{Left: the negative eigenvalue $\mu_0(d)$ of $\cl$, for $0<d<d_c$. Right: the second negative eigenvalue $\mu_1(d)$, which appears for $d>d_c$ (Dirichlet discretization on $[-X,X]$). The dashed line marks $d_c=4.09656\ldots$}
	\label{fig:eig}
\end{figure}

The negative eigenvalue $\mu_0(d)$ of $\cl$, $0<d<d_c$, is shown in Figure \ref{fig:eig}, left. It is increasing in $d$, but it stays well away from zero. 
The second negative eigenvalue $\mu_1(d)$ for $d>d_c$ is shown in Figure \ref{fig:eig}, right. 

For the numerical computation of $J(d)=\dpr{\cl^{-1} \phi'''}{\phi'''}$, we truncate the real line to $[-X, X]$, where $X=\max(80, 70 d)$. This choice is dictated by the decay rate $e^{\f{x}{2d}}$ in \eqref{n:80}, and it guarantees that $\phi'$, $\phi''$, $\phi'''$ are below $10^{-13}$ at $\pm X$. We use a uniform grid $x_j=-X+jh$. The operator $-\p_{xx}$ is discretized by the standard second order finite difference scheme, with homogeneous Neumann boundary conditions $u'(\pm X)=0$. The Neumann conditions are the natural discrete model of the requirement that $u=\cl^{-1} f$ is bounded, since such $u$ converges to constants at $\pm \infty$, with exponentially decaying derivative. The right-hand side $\phi'''(x_j)$ is evaluated from \eqref{n:60}. We solve the resulting (sparse, tridiagonal) linear system, and we compute the inner product $\dpr{u}{\phi'''}$ by the trapezoidal rule. Finally, we perform Richardson extrapolation from $h=0.02$ and $h=0.01$, so that the overall scheme is of order four. We do this for $d\in [0.01, 4.096]$, with step $0.01$ on $[0.01,1]$, step $0.02$ on $[1, 3.9]$, and a finer step near $d_c$.

\begin{figure}[ht]
	\centering
	\includegraphics[width=0.65\textwidth]{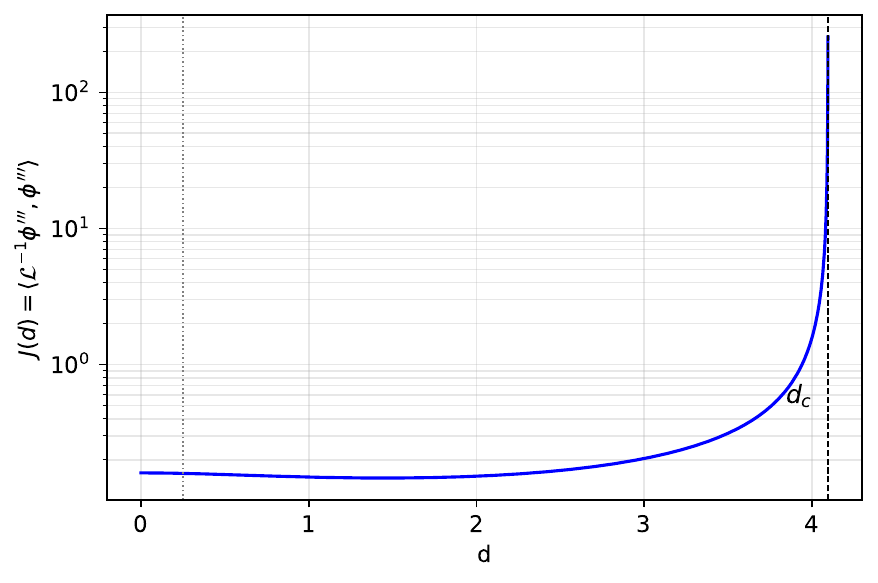}
	\caption{The function $d\to J(d)=\dpr{\cl^{-1} \phi_d'''}{\phi_d'''}$, $d\in [0, d_c)$, in logarithmic scale. The dotted line marks $d=\f{1}{4}$, the dashed line marks $d_c$.}
	\label{fig:2}
\end{figure}

The results are shown in Figure \ref{fig:2}. It turns out that $J(d)$ is positive on $[0, d_c)$. It is decreasing on $(0, 1.46)$, where it varies very little, it attains its minimum $J(1.46)=0.146595$, and then it increases. 
As $d\to d_c-$, $J(d)\to +\infty$ due to the zero resonance at $d=d_c$. Our computations are consistent with a simple pole, $J(d)\approx \f{0.144}{d_c-d}$, as $d\to d_c-$. Note that $J$ is smooth across $d=\f{1}{4}$ and the transition from monotone to non-monotone kinks is not visible at the level of $J(d)$.

\begin{figure}[ht]
	\centering
	\includegraphics[width=0.8\textwidth]{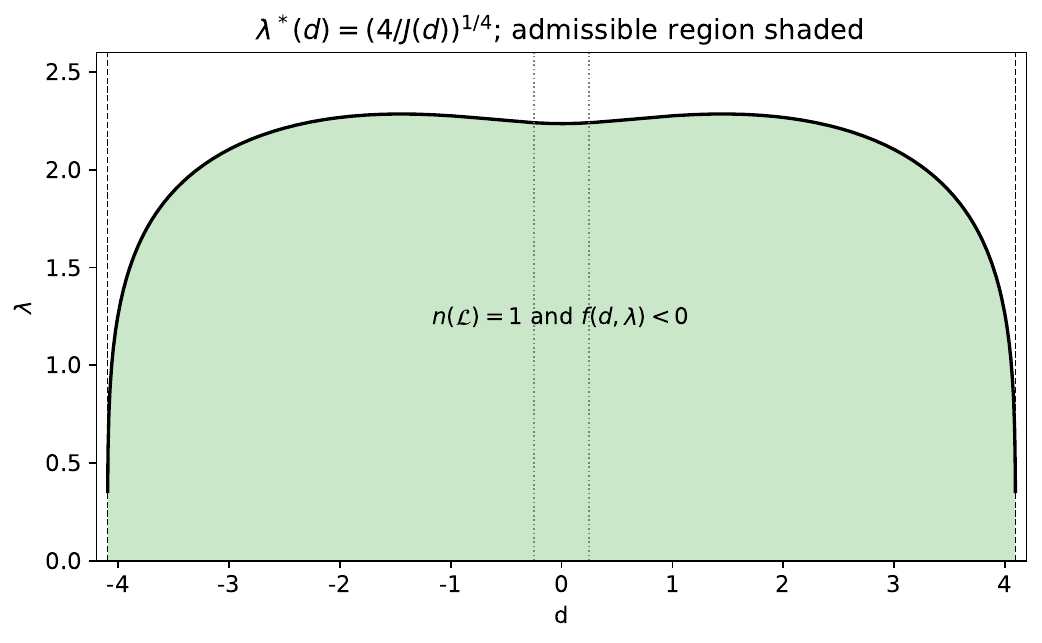}
	\caption{The threshold $\la^*(d)=(4/J(d))^{1/4}$, $|d|<d_c$. In the shaded region below the graph, $n(\cl)=1$ and $f(d,\la)<0$, that is, \eqref{e:20} holds (with $\nu=1$). The dashed lines mark $\pm d_c$, the dotted lines mark $\pm \f{1}{4}$.}
	\label{fig:3}
\end{figure}

Since $J(d)>0$, the function $f(d, \la)=-4+\la^4 J(d)$ is increasing on $(0, \infty)$ as a function of $\la$, with $f(d,0)=-4$. Hence,
\begin{equation}
	\label{n:90}
	f(d, \la)<0 \ \ \textup{if and only if} \ \ 0<\la<\la^*(d):=\left(\f{4}{J(d)}\right)^{\f{1}{4}}.
\end{equation}
The function $\la^*$ is shown in Figure \ref{fig:3}, where the shaded region below its graph is the set of parameters $(d,\la)$, for which both $n(\cl)=1$ and \eqref{e:20} (with $\nu=1$) hold. By \eqref{n:35}, $\la^*(-d)=\la^*(d)$. 

In terms of the original end states $U_\pm$, we have by \eqref{c:29}
$$
\la=\f{U_- - U_+}{2}, \ \ d=c\la^2=\f{U_-^2-U_+^2}{4}.
$$
Thus, the condition $n(\cl)=1$ is equivalent to $|U_-^2-U_+^2|<4 d_c$, while for such kinks, the condition \eqref{e:20} (with $\nu=1$) is equivalent to
$$
U_- - U_+< 2\la^*\left(\f{U_-^2-U_+^2}{4}\right).
$$
Since $\la^*(d)\geq \sqrt{5}$ for $|d|\leq 2.32$, the condition holds if $|U_-^2-U_+^2|\leq 9.28$ and the jump satisfies
\begin{equation}
	\label{v:92}
	U_- - U_+<2\sqrt{5}=4.472.
\end{equation}
\begin{proposition}
	\label{prop: 43}
	Let $U_->U_+$, and let $\phi$ be the corresponding kink, as in \eqref{eq:phi_final}, with $\la, c$ given by \eqref{c:29}. Let $d_c=4.09656\ldots$ be as in \eqref{n:85}, and let $\la^*$ be as in \eqref{n:90}. Assume that
	\begin{equation}
		\label{v:94}
		|U_-^2-U_+^2|<4 d_c, \qquad U_- - U_+< 2\la^*\left(\f{U_-^2-U_+^2}{4}\right).
	\end{equation}
	Then, the operator $\cl=-\p_{xx}+\f{1}{2}\phi'$ satisfies $n(\cl)=1$ and \eqref{e:20} holds.
	If $4d_c<|U_-^2-U_+^2|\leq 20$, then $n(\cl)\geq 2$, while if $|U_-^2-U_+^2|<4 d_c$ and $U_- - U_+> 2\la^*\left(\f{U_-^2-U_+^2}{4}\right)$, then \eqref{e:20} fails.
\end{proposition}
\noindent {\bf Remark:} The conditions in \eqref{v:94} are not independent. Indeed, for fixed $U_- - U_+=2\la$, the first condition is $|U_-+U_+|<\f{2d_c}{\la}$. Since $\la^*(d)\leq 2.2855$, the second condition requires $U_- - U_+<4.572$ in all cases. For $|d|$ close to $d_c$, the admissible jumps are small, as $\la^*(d)\to 0$ as $|d|\to d_c$.

\noindent {\bf Remark:} The computations above are performed with $\nu=1$, while Theorem \ref{theo:10} requires $\nu\in (0,1)$. Note however that the relation $\bar{\cl}[1]=\f{1}{2}\phi'$ still holds, whence 
$$
\dpr{\bar{\cl}^{-1}(\phi'-\la^2\phi''')}{\phi'-\la^2\phi'''}=-4+\la^4 J_\nu(d), \ \ J_\nu(d):=\dpr{\bar{\cl}^{-1}\phi'''}{\phi'''}, 
$$
and the same scheme applies to $\bar{\cl}$. 
Thus, the hypotheses of Theorem \ref{theo:10} hold for $\nu$ close to $1$ and $\la$ below a threshold, which is a small perturbation of $\la^*(d)$.

Let us say a few words about the relation between the computations above and those in \cite{BBHY}. To avoid confusion with the parameter $\nu$ in Theorem \ref{theo:10}, we denote the dispersion coefficient of \cite{BBHY} by $\ka$, so that the KdV-Burgers equation there takes the form $u_t+uu_x=u_{xx}+\ka u_{xxx}$. After the normalization $u_\pm=\mp 1$, the stationary fronts in \cite{BBHY} satisfy (see (3.6) there)
$$
\phi'+\ka\phi''=\f{\phi^2-1}{2}, \qquad \phi(\pm\infty)=\mp 1.
$$
By \eqref{n:35}, the kinks of \cite{BBHY} with parameter $\ka$ are reflections of our kinks with parameter $|\ka|$, and all spectral quantities depend only on $|\ka|=|d|$. 
Thus, the numerics in \cite{BBHY} and the computations of Section \ref{sec:4} concern the same one parameter family of operators, and they can be compared directly.

First, both works agree that the kinks are monotone exactly when $|d|=|\ka|\leq \f{1}{4}$, which is the result of Bona-Schonbek, \cite{BS85}, see also Proposition \ref{prop:20}.

Second, and most importantly, the critical value for $n(\cl)=1$ is the same. In \cite{BBHY}, Section 4, the authors compute an Evans function $\De(\la)$ for the eigenvalue problem $-v''+\f{1}{2}\phi' v=\la v$, $\la<0$ and find that $\De$ has precisely one negative root for $0<|\ka|<\ka_c$, at least two negative roots for $|\ka|>\ka_c$, and that $\De(0)$ changes sign at $\ka_c\approx 4.096$ (see Fig. 3 there). Note that $\De(0)$ is (up to normalization) the Wronskian of the two zero-energy Jost solutions, and so it vanishes exactly at a zero resonance. Our quantity $b(d)$ in Lemma \ref{le:sturm} is of the same nature. Indeed, if $u_-$ denotes the solution of $\cl u_-=0$ with $u_-(x)\to 1$ as $x\to -\infty$, then
$$
u_- u_0'-u_-' u_0=\lim_{x\to -\infty}\left(u_-(x) u_0'(x)-u_-'(x) u_0(x)\right)=b(d),
$$
since the Wronskian is constant. Thus, the two methods detect the same resonance by different numerical means.
Our value $d_c=4.09656\ldots$ agrees with $\ka_c\approx 4.096$ in all the digits reported in \cite{BBHY}. Moreover, \cite{BBHY} finds at least two negative eigenvalues for $|\ka|>\ka_c$, while our computations show that $n(\cl)=2$ for $d\in (d_c, 5]$. Note that \cite{BBHY} does not report the values of the negative eigenvalue, so Figure \ref{fig:eig} provides additional information.

\end{document}